\documentclass[]{interact}
\usepackage{latexsym}
\usepackage{anyfontsize} %the T&F interact.cls file has some non-integer font sizes (like 5.5) so this fixes that warning
\usepackage{tikz} % for diagrams
\usetikzlibrary{cd} %showing a commutative diagram for demonstration purposes; the author should load whatever they need.
\usepackage{color}
\usepackage{hyperref}
\usepackage{url}
\usepackage{breakurl}
\newcommand{\bburl}[1]{\textcolor{blue}{\url{#1}}}

\makeatletter
\newcommand{\monthyear}[1]{%
  \def\@monthyear{\uppercase{#1}}}
\newcommand{\volnumber}[1]{%
  \def\@volnumber{\uppercase{#1}}}
\makeatother

\newcommand{\N}{{\mathbb N}}

\theoremstyle{plain}
\numberwithin{equation}{section}
\newtheorem{thm}{Theorem}[section]
\newtheorem{theorem}[thm]{Theorem}
\newtheorem{lemma}[thm]{Lemma}

\newtheorem{corollary}[thm]{Corollary}
\newtheorem*{restatedlazytheorem}{Theorem~\ref{thm:lazy-terminal-state}}
\newtheorem*{restatedlargesttheorem}{Theorem~\ref{thm:largest-summand-player-two}}
\newtheorem*{restatedinvariant}{Corollary~\ref{cor:intro-invariant}}

\theoremstyle{definition}
\newtheorem{definition}[thm]{Definition}

\newtheorem*{restatedlargestdefinition}{Definition~\ref{def:largest-summand}}

\theoremstyle{remark}

\newtheorem{remark}[thm]{Remark}

\numberwithin{table}{section} %change this and the following line to make globally numbered tables and figures
\numberwithin{figure}{section}

  \usepackage{graphicx}

\begin{document}

\monthyear{Month Year}
\volnumber{Volume, Number}
\setcounter{page}{1}

\title{Variants of the Zeckendorf Game}

\author{
\name{Nico Alberti\textsuperscript{a}, Liwen Cao\textsuperscript{b}, Karol Daniewski\textsuperscript{c}, Naida Gavranovi\'c\textsuperscript{b}, Azmera Gebre\textsuperscript{c}, Steven J. Miller\textsuperscript{c}, Mateo Palomares\textsuperscript{d}, Devayani Pradhan\textsuperscript{d}, and Emily Upton\textsuperscript{e}\thanks{Email addresses: \href{mailto:shiauliren@gmail.com}{\nolinkurl{shiauliren@gmail.com}} (N. Alberti), \href{mailto:lc2007@cam.ac.uk}{\nolinkurl{lc2007@cam.ac.uk}} (L. Cao), \href{mailto:kkd2@williams.edu}{\nolinkurl{kkd2@williams.edu}} (K. Daniewski), \href{mailto:naida.gavranovic@gmail.com}{\nolinkurl{naida.gavranovic@gmail.com}} (N. Gavranovi\'c), \href{mailto:a.gebre0813@gmail.com}{\nolinkurl{a.gebre0813@gmail.com}} (A. Gebre), \href{mailto:sjm1@williams.edu}{\nolinkurl{sjm1@williams.edu}} (S. J. Miller), \href{mailto:mateop@umich.edu}{\nolinkurl{mateop@umich.edu}} (M. Palomares), \href{mailto:pradhand@umich.edu}{\nolinkurl{pradhand@umich.edu}} (D. Pradhan), \href{mailto:emilyupton220@gmail.com}{\nolinkurl{emilyupton220@gmail.com}} (E. Upton).}}
\affil{\textsuperscript{a}Department of Mathematics, Virginia Polytechnic Institute and State University, Blacksburg, VA USA;
       \textsuperscript{b}Department of Mathematics, University of Cambridge, Cambridge, United Kingdom;
       \textsuperscript{c}Department of Mathematics, Williams College, Williamstown, MA USA;
       \textsuperscript{d}Department of Mathematics, University of Michigan, Ann Arbor, MI USA;
       \textsuperscript{e}Department of Mathematics, University of Rhode Island, Kingston, RI USA}
}

\maketitle

{\bf Article type}: research %change commenting to choose the appropriate article type
%Article type: mathematical outreach
%Article type: applications to science
%Article type: Book Review
\bigskip

\begin{abstract}
Every positive integer $n$ has a unique Zeckendorf decomposition as a sum of non-adjacent Fibonacci numbers ($F_1 = 1$, $F_2 = 2$, $F_{N+1}=F_N+F_{N-1}$). In the Zeckendorf Game of Baird-Smith, Epstein, Flint, and Miller, two players start with $n$ coins in box $F_1$ on a board labeled $F_1, F_2, \dots$ and alternate moves from the Fibonacci recurrence: combining coins via $F_{i-1} + F_i \to F_{i+1}$ ($i > 1$) or $2F_1 \to F_2$, or splitting coins via $2F_i \to F_{i-2} + F_{i+1}$ ($i > 2$) or $2F_2 \to F_1 + F_3$. The game always reaches the Zeckendorf decomposition of $n$, and the last legal move wins.

We analyze three variants of this game. In the \emph{largest-summand Zeckendorf game}, the first player to occupy the largest Zeckendorf summand of $n$ wins; we prove Player~2 has a winning strategy for all $n > 2$. In the \emph{lazy Fibonacci game}, restricting moves to $2F_1 \to F_2$ and splits yields a unique terminal state (the lazy Fibonacci decomposition) and a fixed game length, so $n$ alone determines the winner. Finally, we construct polynomial invariants relating combining and splitting moves to the shortest game length, and extend them to an \emph{$m$-branch Zeckendorf game} sharing a root $F_1$ to prove termination and establish exact and bounded game lengths.
\end{abstract}

\begin{keywords}
Zeckendorf decomposition; Zeckendorf game; lazy Fibonacci decomposition; combinatorial games; polynomial invariants
\end{keywords}

%%%%%%%%%%%%%%%%%%%%%%%%%%%%%%%%%%%%%%%%%
\section{Introduction}

% Paragraph 1 (adds MillerWang2014)
A fundamental property of the Fibonacci numbers is Zeckendorf's theorem \cite{Zec72}: every positive integer $n$ can be written uniquely as a sum of distinct, non-adjacent Fibonacci numbers. This representation is called the \emph{Zeckendorf decomposition} of $n$, and uniqueness requires indexing the Fibonacci numbers as \mbox{$F_1\ =\ 1$}, \mbox{$F_2\ =\ 2$}, and \mbox{$F_{n+1}\ =\ F_n+F_{n-1}$} for $n>2$. Note that this indexing omits 0 and the repeated initial $1$ of the standard sequence $0, 1, 1, 2, 3, 5, 8, \dots$, which would otherwise violate uniqueness. A version of this decomposition result was established considerably earlier by Lekkerkerker \cite{Lek52}, though because Lekkerkerker's paper was written in Dutch, it remained comparatively obscure outside a small readership. Subsequent foundational work showed that the Fibonacci numbers are in fact the unique sequence possessing this non-adjacent representation property \cite{Day60}, studied the broader combinatorial structure of Fibonacci representations and their dual ``lazy'' (or maximal) decompositions \cite{Brown1965, Car68}, and established Gaussian limiting behavior for the number of summands in Zeckendorf decompositions \cite{KKMW11} and their generalizations to positive linear recurrence sequences \cite{MillerWang2014}.

Building on this decomposition, Baird-Smith, Epstein, Flint, and Miller \cite{BairdSmith2020TheZeckGame} introduced the \emph{Zeckendorf Game}, a two-player combinatorial game played on the Fibonacci numbers themselves. Starting from $n$ copies of $F_1$, players alternate turns applying combining and splitting moves derived from the Fibonacci recurrence until no legal moves remain, with the last player to move winning. In the classical two-player setting, Baird-Smith et al.~\cite{BairdSmith2020TheZeckGame} proved that every game terminates at the unique Zeckendorf decomposition of $n$, established non-constructively via a strategy-stealing argument that Player~2 has a winning strategy for all $n > 2$, and showed that the shortest possible game has length $n - Z(n)$ (where $Z(n)$ is the number of summands in the Zeckendorf decomposition of $n$). While their initial upper bound on game length was $O(n \log n)$ \cite{BairdSmith2020TheZeckGame}, later work significantly sharpened these bounds: Li et al.~\cite{LiEtAl2020} obtained a linear upper bound in $n$ through the study of deterministic Zeckendorf games, and Cusenza et al.~\cite{CusenzaEtAl2022} refined the upper bound and proved that the longest possible game is achieved by prioritizing splitting moves whenever available.

% Paragraph 3 (adds BattermanEtAl2023)
Since its introduction, the Zeckendorf Game has inspired a growing 
literature exploring structural generalizations, rule modifications, 
and probabilistic properties. Baird-Smith et al.~\cite{BairdSmith2019TheGen} 
extended the game to positive linear recurrence sequences (such as 
the $k$-nacci numbers) in the \emph{Generalized Zeckendorf Game}, 
and Miller, Sosis, and Ye~\cite{MillerSosisYe2022} further investigated 
winning strategies in these generalized settings. Miller and 
Newlon~\cite{MillerNewlon2020} explored an alternative decomposition 
framework in the \emph{Fibonacci Quilt Game}, while Cheigh 
et al.~\cite{CheighEtAl2025} investigated the Gaussian behavior 
of random Zeckendorf games. More recent variants modify how moves 
are executed or how summands are arranged on the board: Batterman 
et al.~\cite{BattermanEtAl2023} studied the \emph{Reversed Zeckendorf 
Game}, Garcia-Fernandezsesma et al.~\cite{GarciaFernandezsesmaEtAl2024} 
introduced the \emph{Accelerated Zeckendorf Game}, in which players 
may apply multiple identical moves in a single turn, and Bortnovskyi 
et al.~\cite{bortnovskyi2026} studied the \emph{Ordered Zeckendorf 
Game}, where summands are arranged in an ordered tuple and moves 
are restricted to adjacent entries, yielding quadratic maximal 
game lengths.

We expand this framework along three complementary directions---altering the winning condition, restricting the permitted move set (which naturally recovers Brown's lazy Fibonacci decomposition \cite{Brown1965}), and generalizing the underlying board topology---while introducing a family of polynomial invariants that relate move counts directly to game length in both the classical and multi-branch settings.

This paper is a companion to \cite{AlbertiEtAlLongest},
in which we study the structure and length of longest
Zeckendorf games. For consistency, the two papers share
some introductory material, definitions, and notations.

We describe the two-player Zeckendorf Game as in \cite{BairdSmith2020TheZeckGame} but in terms of coins and boxes.

\begin{definition}[The Zeckendorf Game]
At the beginning of the game, there are $n$ indistinguishable coins in box $F_1$. On each turn, a player performs one of the following moves.
\begin{enumerate}
\item \textbf{Combining.} If there are coins in consecutive boxes $F_{i-1}$ and $F_i$ (for $i > 1$), a player may remove them and place one coin in $F_{i+1}$: $F_{i-1} + F_i \to F_{i+1}$.
\item \textbf{Splitting.} If two coins occupy the same box $F_i$ (for $i > 2$), a player may remove them and place one coin in each of $F_{i-2}$ and $F_{i+1}$: $2F_i \to F_{i-2} + F_{i+1}$.
\end{enumerate}
The boundary cases are: two coins in $F_1$ may be replaced by one coin in $F_2$ ($2F_1 \to F_2$), and two coins in $F_2$ may be replaced by one coin in $F_1$ and one in $F_3$ ($2F_2 \to F_1+F_3$). These are considered a combining move and a splitting move, respectively.

The game ends when no legal move remains, and the player who makes the final legal move wins.
Note that these moves follow from the Fibonacci recurrence relation.
\end{definition}

\begin{remark}[Coins carry value]
We can think of a coin in box $F_i$ as carrying \emph{value} $F_i$. Both types of move conserve total value: $F_{i-1}+F_i \ = \  F_{i+1}$ for combining, and $2F_i \ = \  F_{i-2}+F_{i+1}$ for splitting. Consequently, every state reachable from the initial $n$ coins in $F_1$ represents the same integer $n$.
\end{remark}

We introduce some further notation and state some main results.
To analyze gameplay, we label the legal moves by index. The combining moves are
\begin{equation}
C_1:\quad 2F_1 \longrightarrow F_2,
\qquad\text{and}\qquad
C_i:\quad F_{i-1} + F_i \longrightarrow F_{i+1} \quad (i \ge 2),
\end{equation}
while the splitting moves are
\begin{equation}
S_2:\quad 2F_2 \longrightarrow F_1 + F_3,
\qquad\text{and}\qquad
S_j:\quad 2F_j \longrightarrow F_{j-2} + F_{j+1} \quad (j \ge 3).
\end{equation}
For a completed Zeckendorf game starting with $n$ coins, we let $MC_i$ and $MS_j$ denote the total numbers of moves $C_i$ and $S_j$, respectively. We write $L$ for the total length of the game, $L^{\min}$ for the length of a shortest game on $n$, and $T$ for the largest Fibonacci index appearing in the Zeckendorf decomposition of $n$, setting $r = T - 1$.

We now state the key results on Zeckendorf games that we use
throughout this paper. Both results can be found in
\cite{BairdSmith2020TheZeckGame}.

\begin{theorem}
For every positive integer $n$, every Zeckendorf game starting
with $n$ coins in box $F_1$ terminates after finitely many moves
at the Zeckendorf decomposition of $n$.
\end{theorem}

\begin{theorem}
\label{thm:player-two}
For every integer $n>2$, Player 2 has a winning strategy
in the Zeckendorf game.
\end{theorem}

\begin{definition}[Number of summands in the Zeckendorf decomposition]
The number of Fibonacci summands in the Zeckendorf decomposition
of $n$ is denoted by $Z(n)$.
\end{definition}

We investigate the structure of the Zeckendorf game by varying three aspects of the game: the winning condition, the permitted move set, and the underlying board topology.

Our first variant keeps the initial configuration and legal moves intact, but changes the winning condition to test whether Player~2's advantage persists when the game can end early.

\begin{definition}[The largest-summand Zeckendorf game]
\label{def:largest-summand}
The largest-summand Zeckendorf game has the same initial
configuration and legal moves as the original Zeckendorf game.
However, the winner is the first player to place a coin in
the box corresponding to the largest Fibonacci summand
in the Zeckendorf decomposition of $n$.
\end{definition}

As stated in Theorem~\ref{thm:player-two}, Player 2 has a
winning strategy in the original Zeckendorf game for every
integer $n>2$. We prove that the same holds for the
largest-summand Zeckendorf game.

\begin{theorem}
\label{thm:largest-summand-player-two}
For every integer $n>2$, Player 2 has a winning strategy
in the largest-summand Zeckendorf game.
\end{theorem}

Restricting the legal moves provides a natural way to better
understand the structure of the Zeckendorf game. This motivates
our next variant.

\begin{definition}[The lazy Fibonacci game]
The lazy Fibonacci game has the same initial configuration
as the original Zeckendorf game, but permits only the combining
move $C_1$ and the splitting moves $S_i$ for $i\geq2$.
The game ends when none of these moves is available.
\end{definition}

The classical Zeckendorf decomposition is ``greedy'' by using the largest possible Fibonacci summands and thereby prohibiting consecutive ones. In contrast, restricting play to $C_1$ and splitting moves prevents coins from merging upward unnecessarily. The resulting terminal state is the \emph{lazy Fibonacci decomposition}, which uses as many small Fibonacci summands as possible without repetition and consequently prohibits consecutive zeros instead of consecutive ones.

\begin{definition}
\label{def:lazy-decomposition}
Let $n\geq1$. A \emph{lazy Fibonacci decomposition} of $n$
is an expression
\begin{equation}
n\ =\ \sum_{i=1}^{t}\lambda_iF_i,
\end{equation}
where
\begin{equation}
\lambda_i\in\{0,1\},\qquad \lambda_t\ =\ 1,
\end{equation}
and
\begin{equation}
\lambda_i+\lambda_{i+1}\geq1
\qquad\text{for every }1\leq i<t.
\end{equation}
Equivalently, the finite binary word
$\lambda_1\lambda_2\cdots\lambda_t$
contains no two consecutive zeros. Consecutive ones are permitted.
\end{definition}

\begin{theorem}[The terminal state of the lazy Fibonacci game]
\label{thm:lazy-terminal-state}
For every positive integer $n$, every lazy Fibonacci game starting with $n$ coins in box $F_1$ terminates after finitely
many moves at the lazy Fibonacci decomposition of $n$,
independently of the choices made during play.
\end{theorem}

One of our main results is a family of invariants that reveals
relationships between the combining and splitting moves in
the original Zeckendorf game. These invariants connect any
game played until no legal moves remain to a shortest game
of the same integer. In particular, they allow us to compute
its total length from the number of occurrences of each
combining move, reducing the analysis of game length to
counting combining moves. They also provide the basis for
our analysis of the third variant, the $m$-branch Zeckendorf game.

\begin{corollary}
\label{cor:intro-invariant}
For every completed Zeckendorf game of $n$,
\begin{equation}\label{eq:display-005}
MC_i+MS_i-MS_{i+1}\ = \ MC_i^{\min},
\qquad
1\leq i\leq T-1,
\end{equation}
where $MS_1\ = \ 0$ and $MC_i^{\min}$ denotes the number of moves
$C_i$ in a shortest game of $n$.
\end{corollary}

% \begin{corollary}
% \label{cor:intro-length}
% The length $L$ of any Zeckendorf game of $n$ satisfies
% \begin{equation}\label{eq:display-006}
% L-L^{\min}
% \ = \ 
% \sum_{i=1}^{r-1}
% (r-i)\left(MC_i-MC_i^{\min}\right).
% \end{equation}
% \end{corollary}

% Note that $L^{\min}=n-Z(n)$ \cite[Theorem~1.3]{BairdSmith2020TheZeckGame}.

As an application of the polynomial invariants established
above, we recover a formula equivalent to
\cite[Eq.~(3.16)]{CusenzaEtAl2022}.
For any completed Zeckendorf game of $n$ of length $L$,
we have
\begin{equation}\label{eq:display-006}
L-L^{\min}
\ = \
\sum_{i=1}^{r-1}
(r-i)\left(MC_i-MC_i^{\min}\right),
\end{equation}
where $L^{\min}=n-Z(n)$
\cite[Theorem~1.3]{BairdSmith2020TheZeckGame}.
Using polynomial invariants, we extend this approach to our
third variant, the $m$-branch Zeckendorf game, to analyze
the lengths of games in this more general setting.

\begin{definition}[The $m$-branch Zeckendorf game]
\label{def:m-branch}
Fix $m \ge 1$. There is a single, shared box $F_1$ which is the root. For each branch $b \in \{1,\dots,m\}$, there is a separate sequence of boxes $F_{2,b}, F_{3,b}, F_{4,b},\dots$, so that boxes $F_{i,b}$ and $F_{i,b'}$ for $b \ne b'$ are distinct boxes even though they carry the same Fibonacci label $F_i$. The game begins with $n$ coins in the shared box $F_1$ and no coins anywhere else. On each turn, a player performs one of the following moves:
\begin{itemize}
\item \textbf{Branch-choice combining, $C_{1, b}$.} Remove two coins from the shared box $F_1$ and place one coin in $F_{2,b}$, for a branch $b$ of the player's choosing.
\item \textbf{Within-branch combining, $C_{i, b}$ ($i\ge2$).} Exactly as in the one-branch game, performed entirely within a single branch $b$: remove one coin from each of $F_{i-1,b}$ and $F_{i,b}$ (or from $F_1$ and $F_{2,b}$ when $i\ = \ 2$) and place one coin in $F_{i+1,b}$.
\item \textbf{Within-branch splitting, $S_{i, b}$ ($i\ge3$).} Remove two coins from $F_{i,b}$ and place one coin in each of $F_{i-2,b}$ (or the shared $F_1$, when $i\ = \ 3$) and $F_{i+1,b}$.
\item \textbf{Branch-to-root splitting, $S_{2, b}$.} Remove two coins from $F_{2,b}$, place one coin in $F_{3,b}$, and place one coin back in the \emph{shared} box $F_1$.
\end{itemize}
\end{definition}

\begin{figure}[h]
  \centering
  \includegraphics[draft=false, width=\linewidth]{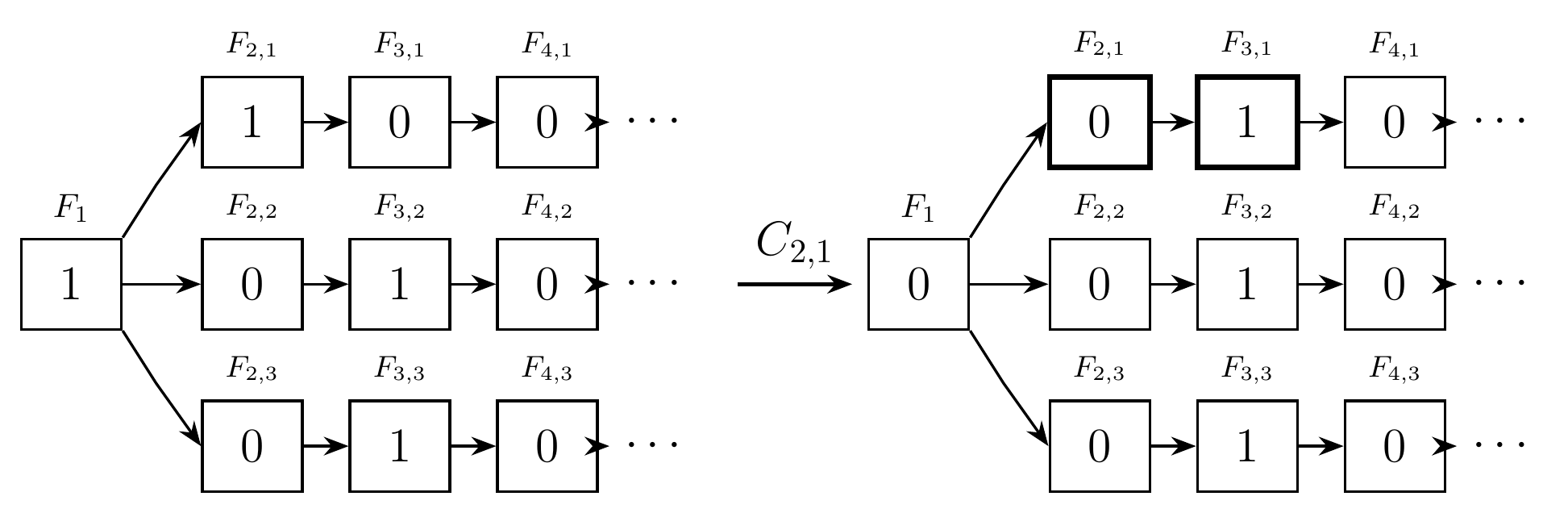}
  \caption{Effect of the $C_{2,1}$ move on a 3-branch board.}
  \label{fig:branch-move}
\end{figure}

We prove that this game always terminates
and characterize the possible terminal decompositions on the
branches. In contrast to the original Zeckendorf game, where Player~2 has a 
winning strategy for all $n>2$, either player can have a winning 
strategy in the $m$-branch game. Indeed, Player~2 wins for $n=3$, 
regardless of the number of branches, while one can verify 
computationally that Player~1 has a winning strategy for $m=4$ 
and $n=15$. We omit the proof of the latter. The invariant from
Corollary~\ref{cor:intro-invariant} extends, index by index,
to the $m$-branch game (Section~\ref{sec:m-branch}), where its
value depends only on $n$ and the terminal branch tuple
$(n_1,\dots,n_m)$. Although coins may move between branches
in different ways, these invariants constrain the numbers of
combining and splitting moves using only the initial value
and the terminal branch tuple.

The remainder of the paper is organized as follows. In Section~\ref{sec: the largest summand zeck game}, we analyze the largest-summand Zeckendorf game and prove Theorem~\ref{thm:largest-summand-player-two} by adapting the strategy-stealing argument of \cite{BairdSmith2020TheZeckGame}. In Section~\ref{sec: the lazy fib game}, we study the lazy Fibonacci game, establishing confluence, proving Theorem~\ref{thm:lazy-terminal-state}, and deriving an exact formula for its game length that determines the winner for every $n$. 
Finally, in Section~\ref{sec:game-variants}, we introduce a family 
of polynomial invariants for the classical game and apply them 
to express game length in terms of combining moves 
(Subsection~\ref{subsec: poly inv}), before extending these 
invariants to the $m$-branch Zeckendorf game 
(Subsection~\ref{sec:m-branch}).

%%%%%%%%%%%%%%%%%%%%%%%%%%%%%%%%%%%%%%%%%
\section{The Largest-Summand Zeckendorf Game}\label{sec: the largest summand zeck game}

We begin by recalling the definition of the game.

\begin{restatedlargestdefinition}[The largest-summand Zeckendorf game]
The largest-summand Zeckendorf game has the same initial
configuration and legal moves as the original Zeckendorf game.
However, the winner is the first player to place a coin in
the box corresponding to the largest Fibonacci summand
in the Zeckendorf decomposition of $n$.
\end{restatedlargestdefinition}

\begin{lemma}
The largest-summand Zeckendorf game terminates after finitely
many moves for every integer $n\geq2$.
\end{lemma}

\begin{proof}
The legal moves are the same as those of the original
Zeckendorf game. By
\cite[Theorem~1.2]{BairdSmith2020TheZeckGame}, any sequence of play
continued until no legal moves remain reaches the Zeckendorf
decomposition of $n$ after finitely many moves. Since this
decomposition contains the largest Zeckendorf summand, that
summand must appear no later than the end of such a sequence.
The largest-summand game therefore terminates after finitely
many moves.
\end{proof}

\begin{restatedlargesttheorem}
For every integer $n>2$, Player 2 has a winning strategy
in the largest-summand Zeckendorf game.
\end{restatedlargesttheorem}

\begin{proof}
We begin by proving that for every $n \in \{3, 4, 5, 6, 7\}$, Player $2$ has a winning strategy. We check these cases directly:
\begin{equation}
\begin{aligned}
n=3:\quad
&3F_1 \xrightarrow{C_1} F_1+F_2
\xrightarrow{C_2} F_3,\\[2mm]
n=4:\quad
&4F_1 \xrightarrow{C_1} 2F_1+F_2
\xrightarrow{C_2} F_1+F_3,\\[2mm]
n=5:\quad
&5F_1 \xrightarrow{C_1} 3F_1+F_2
\xrightarrow{C_2} 2F_1+F_3
\xrightarrow{C_1} F_2+F_3
\xrightarrow{C_3} F_4,\\[2mm]
n=6:\quad
&6F_1 \xrightarrow{C_1} 4F_1+F_2
\xrightarrow{C_2} 3F_1+F_3
\xrightarrow{C_1} F_1+F_2+F_3
\xrightarrow{C_3} F_1+F_4,\\[2mm]
n=7:\quad
&7F_1
\xrightarrow{C_1} 5F_1+F_2
\xrightarrow{C_2} 4F_1+F_3
\xrightarrow{C_1} 2F_1+F_2+F_3
\xrightarrow{C_3} 2F_1+F_4.
\end{aligned}
\end{equation}

Note that in each of the games presented above, all of Player~1's
moves are forced, since there is exactly one legal move available
on each of Player~1's turns. We may now assume that $n\geq8$. Throughout the proof, a position is called winning or losing
for the player whose turn it is, assuming optimal play by
both players. Since the target summand is at least
$F_5=8$, none of the positions considered below is terminal.

Suppose, for contradiction, that Player $1$ has a winning
strategy for some such $n$. Then $nF_1$ is a winning position.
Since the opening move is forced, the position
$(n-2)F_1+F_2$ must be a losing position.

At this point, Player $2$ has two possible moves. Both
resulting positions,
\begin{equation}
(n-4)F_1+2F_2
\qquad\text{and}\qquad
(n-3)F_1+F_3,
\end{equation}
must therefore be winning. It suffices to consider the latter.

The only legal move from $(n-3)F_1+F_3$ is
\begin{equation}
(n-3)F_1+F_3
\xrightarrow{C_1}
(n-5)F_1+F_2+F_3.
\end{equation}
Hence $(n-5)F_1+F_2+F_3$ must be losing. Every position
reachable from it in one move must therefore be winning.
In particular, both
\begin{equation}
(n-5)F_1+F_4
\qquad\text{and}\qquad
(n-6)F_1+2F_3
\end{equation}
are winning.

The only legal move from $(n-5)F_1+F_4$ is
\begin{equation}
(n-5)F_1+F_4
\xrightarrow{C_1}
(n-7)F_1+F_2+F_4.
\end{equation}
Consequently, $(n-7)F_1+F_2+F_4$ is losing.

Now consider the winning position $(n-6)F_1+2F_3$.
Its only legal moves lead to
\begin{equation}
(n-6)F_1+2F_3
\xrightarrow{S_3}
(n-5)F_1+F_4
\end{equation}
or
\begin{equation}
(n-6)F_1+2F_3
\xrightarrow{C_1}
(n-8)F_1+F_2+2F_3.
\end{equation}
The first position is winning, as established above.
The second is also winning, since it has a move to the
losing position $(n-7)F_1+F_2+F_4$:
\begin{equation}
(n-8)F_1+F_2+2F_3
\xrightarrow{S_3}
(n-7)F_1+F_2+F_4.
\end{equation}

Thus every legal move from $(n-6)F_1+2F_3$ leads to a
winning position, so this position must be losing.
This contradicts our earlier conclusion that it is winning.
Therefore Player $1$ cannot have a winning strategy.
Since the game terminates and has no draws, Player $2$
has a winning strategy.

\begin{figure}[htbp]
    \centering
    \includegraphics[width=\textwidth]{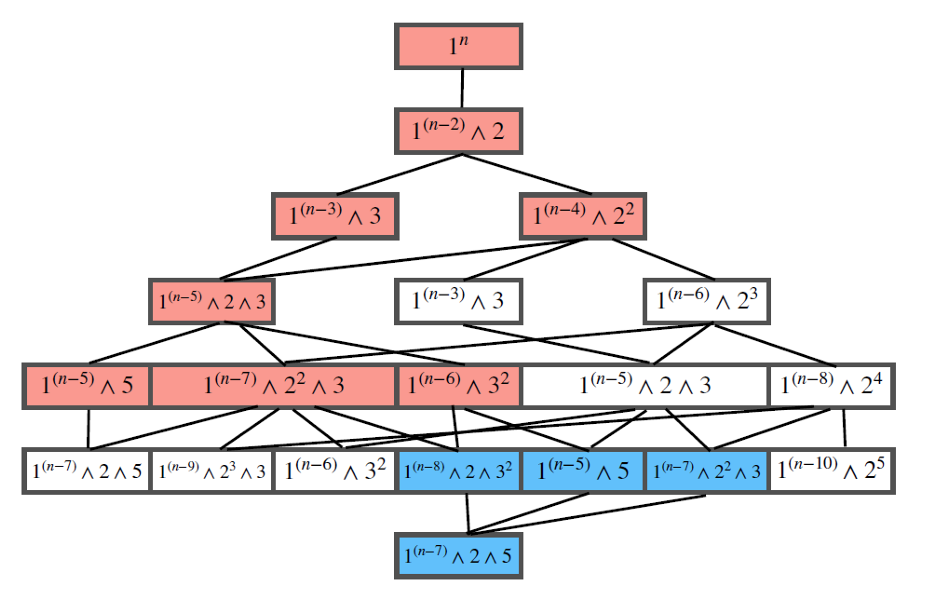}
    \caption{The initial structure of the Zeckendorf game tree.
    Reproduced from \cite{BairdSmith2020TheZeckGame}.}
    \label{fig:game-tree}
\end{figure}

\end{proof}

\begin{remark}
Our non-constructive proof that Player $2$ has a winning
strategy for every $n>2$ adapts the strategy-stealing argument
of Baird-Smith, Epstein, Flint, and Miller
\cite{BairdSmith2020TheZeckGame} for the original Zeckendorf game.

The same argument applies to other winning conditions,
provided that all positions used in the strategy-stealing
argument remain nonterminal and the modified game is finite
and has no draws. For example, one may consider winning by
first producing the second-largest summand, or by first
reaching a position containing two largest-summands of the
Zeckendorf decomposition. These variants require appropriate
restrictions on $n$ to ensure that the target summands exist
and that the game does not end within the portion of the
game tree used in the argument.
\end{remark}

%%%%%%%%%%%%%%%%%%%%%%%%%%%%%%%%%%%%%%%%%
\section{The Lazy Fibonacci Game}\label{sec: the lazy fib game}

We now study the lazy Fibonacci game defined in the introduction. This game leads to a Fibonacci decomposition that
may be viewed as a counterpart to the Zeckendorf decomposition:
instead of prohibiting consecutive ones, its coefficient
sequence prohibits consecutive zeros in the final decomposition. We begin by stating
the existence and uniqueness of this decomposition.

\begin{theorem}
The lazy Fibonacci decomposition of a number $n \in \N$ exists and is unique.
\end{theorem}

\begin{proof}
See \cite[Theorem 1]{Brown1965}.
\end{proof}

\begin{restatedlazytheorem}
For every positive integer $n$, every lazy Fibonacci game
starting with $n$ copies of $F_1$ terminates after finitely
many moves at the lazy Fibonacci decomposition of $n$,
independently of the choices made during play.
\end{restatedlazytheorem}

\begin{proof}[Proof of Theorem~\ref{thm:lazy-terminal-state}]
Recall that
\begin{equation}
C_1:\ 2F_1\longrightarrow F_2,
\end{equation}
and
\begin{equation}
S_2:\ 2F_2\longrightarrow F_1+F_3,
\qquad
S_i:\ 2F_i\longrightarrow F_{i-2}+F_{i+1}\quad(i\geq3).
\end{equation}

We first show that in this game, the order of moves does not
affect the terminal state. Indeed, each legal move removes
coins from exactly one box and adds coins to other boxes.
Since distinct move types remove coins from distinct boxes,
performing one legal move can never disable a different
legal $C_1$ or $S_i$ move. Moreover, the net changes of any
two distinct legal moves commute, so performing them in
either order is legal and leads to the same state.
Because the legal moves form a subset of those in the
original Zeckendorf game, every lazy Fibonacci game
terminates after finitely many moves. We now show by induction on the combined length of two legal
sequences of moves that they can always be extended to reach
a common state. The claim is immediate if either sequence is
empty. Suppose there is an initially legal move that appears
in both sequences. By local commutativity, its first occurrence
can be moved to the beginning of each sequence without affecting
legality or the resulting states. Removing this common initial
move, the claim follows by induction.

Otherwise, let $A_1$ and $B_1$ be the first moves of the two
sequences. Since neither appears in the other sequence, $B_1$
remains legal throughout the first sequence, and $A_1$ remains
legal throughout the second. We may therefore append these moves
to the respective sequences and, by local commutativity, move
them to the beginning. Both sequences can now be arranged to
begin with $A_1,B_1$. Removing these two common initial moves
reduces the combined length by two, and the claim follows
by induction. Since every lazy Fibonacci game terminates after finitely
many moves, and any two legal sequences can be extended to
reach a common state, every maximal sequence of moves must
reach the same terminal state.

We now prove by induction on $n$ that this terminal state is the lazy
Fibonacci decomposition of $n$. The statement is clear for $n\ = \ 1$.

Assume the claim holds for $n-1$. Since the terminal state does not depend on the order of moves, we may set one coin aside, reduce the remaining $n-1$ coins to their terminal state, and then process the remaining coin. Formally, color one of the $n$ initial coins in $F_1$ red and the remaining $n-1$ coins blue. By the induction hypothesis, exhausting all legal moves involving only blue coins leaves them in the lazy Fibonacci decomposition of $n-1$.

If this decomposition contains no $F_1$, then adding the red $F_1$
simply changes the digit, $\lambda_1$, from $0$ to $1$. The resulting
decomposition still has distinct summands and no two consecutive
missing Fibonacci numbers, and hence is the lazy decomposition of $n$.

Otherwise, let the first block of occupied boxes in the lazy
decomposition of $n-1$ be
\begin{equation}
F_1+F_2+\cdots+F_r,
\end{equation}
where $F_{r+1}$ is the first empty box (possibly beyond the largest occupied box). Adding the red $F_1$ creates $2F_1$.
Applying $C_1$ and then performing the resulting chain of forced moves across this initial block transforms
\begin{equation}
2F_1+F_2+\cdots+F_r
\end{equation}
into an alternating string of occupied and empty boxes ending with an
occupied $F_{r+1}$. Explicitly, the new first block is
\begin{equation}
\begin{cases}
F_2+F_4+\cdots+F_{r+1}, & r\text{ odd},\\[2mm]
F_1+F_3+\cdots+F_{r+1}, & r\text{ even}.
\end{cases}
\end{equation}
Consequently, all coefficients are again in $\{0,1\}$ and there are no
two consecutive empty boxes. The boxes above $F_{r+1}$ are unchanged,
so the whole resulting state is a lazy Fibonacci decomposition of $n$.

By uniqueness of the lazy Fibonacci decomposition, this state is the
lazy Fibonacci decomposition of $n$.
\end{proof}

\begin{theorem}[Length of the lazy Fibonacci game]
Let
\begin{equation}
n\ = \ \sum_{j=1}^{T}\lambda_j F_j
\end{equation}
be the lazy Fibonacci decomposition of $n$. Then, in any
completed lazy Fibonacci game, the number of splitting
moves $S_i$ is given by
\begin{equation}
MS_i\ = \ \sum_{j=i+1}^{T}(F_{j-i+1}-1)\lambda_j,
\end{equation}
for every $2\leq i\leq T-1$. Furthermore, the length of
the game is given by
\begin{equation}
L_{\mathrm{lazy}}\ = \
\sum_{j=1}^{T}(F_{j+2}-j-2)\lambda_j.
\end{equation}
\end{theorem}

\begin{proof}
Since splitting moves preserve the number of coins and
$C_1$ is the only permitted combining move, we have
\begin{equation}
MC_1\ = \ n-\sum_{j=1}^{T}\lambda_j.
\end{equation}

Counting the net change in the number of coins in box
$F_{i+1}$, for $2\leq i\leq T-1$, gives
\begin{equation}
MS_i\ = \ \lambda_{i+1}+2MS_{i+1}-MS_{i+3}.
\end{equation}
Using the boundary conditions
$MS_T\ = \ MS_{T+1}\ = \ MS_{T+2}\ = \ 0$
and the Fibonacci identity
$2F_k-F_{k-2}\ = \ F_{k+1}$,
backward induction yields
\begin{equation}
MS_i\ = \ \sum_{j=i+1}^{T}(F_{j-i+1}-1)\lambda_j.
\end{equation}

Consequently, using the Fibonacci summation identity,
we obtain
\begin{equation}
\begin{aligned}
L_{\mathrm{lazy}}
&\ = \ MC_1+\sum_{i=2}^{T-1}MS_i\\
&\ = \ \sum_{j=1}^{T}(F_j-1)\lambda_j
+\sum_{j=3}^{T}\lambda_j
\sum_{k=2}^{j-1}(F_k-1)\\
&\ = \ \sum_{j=1}^{T}(F_{j+2}-j-2)\lambda_j,
\end{aligned}
\end{equation}
as required.
\end{proof}

\begin{remark}
In contrast to the original Zeckendorf game, where game length depends on the players' choices, the preceding theorem shows that the length of the lazy Fibonacci game depends only on the lazy Fibonacci decomposition of $n$. Consequently, the winner is determined purely by parity: Player~1 wins if $\sum_{j=1}^{T}(F_{j+2}-j-2)\lambda_j$ is odd, and Player~2 wins if it is even.
\end{remark}

%%%%%%%%%%%%%%%%%%%%%%%%%%%%%%%%%%%%%%%%%
\section{$m$-Branch Zeckendorf Game} \label{sec:game-variants}

To analyze move counts in the $m$-branch Zeckendorf game, 
we first develop a family of polynomial invariants for the 
classical one-branch game and use them to express total game 
length purely in terms of combining moves 
(Subsection~\ref{subsec: poly inv}). In 
Subsection~\ref{sec:m-branch}, we extend these invariants 
to the $m$-branch setting.

\subsection{Polynomial invariants}\label{subsec: poly inv}
Consider a Zeckendorf game starting from $n$ coins in box $F_1$, corresponding to a value of $F_1$.
After $k$ moves, let $a_i^{(k)}$ denote the number of coins in box $i$. Define
\begin{equation}
p_1^{(k)}(x)
\ := \ 
\sum_{i=1}^{T} a_i^{(k)}x^i,
\end{equation}
where $T$ is the largest Fibonacci index appearing in the Zeckendorf decomposition of $n$.

Let
\begin{equation}
\phi\ := \ \frac{1+\sqrt{5}}{2},
\qquad
\psi\ := \ \frac{1-\sqrt{5}}{2}
\end{equation}
be the two roots of
\begin{equation}
x^2-x-1\ = \ 0.
\end{equation}

The motivation for evaluating $p_1^{(k)}(x)$ at the golden ratio $\phi$ is algebraic cancellation. Because $\phi$ satisfies $\phi^2 - \phi - 1 = 0$, every interior combining move $C_i$ ($i \ge 2$) and every interior splitting move $S_j$ ($j \ge 3$) leaves $p_1^{(k)}(\phi)$ unchanged. Evaluating at $\phi$ therefore filters out all interior activity and isolates the boundary moves $C_1$ and $S_2$.

\begin{lemma}
For a Zeckendorf game of $n$, define $p_1^{\mathrm{start}}(x)\ = \ nx$ and let $p_1^{\mathrm{final}}(x)$ be the polynomial corresponding
to the Zeckendorf decomposition. Then
\begin{equation}
\frac{
p_1^{\mathrm{final}}(\phi)
-
p_1^{\mathrm{start}}(\phi)
}{\psi}
\ = \ 
MC_1-MS_2.
\end{equation}
\end{lemma}

\begin{proof}
We examine the change in $p_1^{(k)}(\phi)$ after the $(k+1)$\textsuperscript{st} move under each legal move.

Suppose first that the $(k+1)$\textsuperscript{st} move is
\begin{equation}
C_i:\quad F_{i-1}+F_i\longrightarrow F_{i+1},
\qquad i\geq 2.
\end{equation}

The corresponding change in the polynomial is
\begin{equation}
\begin{aligned}
p_1^{(k+1)}(\phi)-p_1^{(k)}(\phi)
&\ = \ 
-\phi^{i-1}-\phi^i+\phi^{i+1} \\
&\ = \ 
\phi^{i-1}(\phi^2-\phi-1) \\
&\ = \ 0.
\end{aligned}
\end{equation}

Now suppose that the move is
\begin{equation}
S_j:\quad 2F_j\longrightarrow F_{j-2}+F_{j+1},
\qquad j\geq 3.
\end{equation}
Then
\begin{equation}
\begin{aligned}
p_1^{(k+1)}(\phi)-p_1^{(k)}(\phi)
&\ = \ 
\phi^{j-2}-2\phi^j+\phi^{j+1} \\
&\ = \ 
\phi^{j-2}(1-2\phi^2+\phi^3) \\
&\ = \ 0.
\end{aligned}
\end{equation}

For the move $C_1$, we obtain
\begin{equation}
\begin{aligned}
p_1^{(k+1)}(\phi)-p_1^{(k)}(\phi)
&\ = \ 
\phi^2-2\phi \\
&\ = \ 
1-\phi \\
&\ = \ 
\psi.
\end{aligned}
\end{equation}

For the move $S_2$, we obtain
\begin{equation}
\begin{aligned}
p_1^{(k+1)}(\phi)-p_1^{(k)}(\phi)
&\ = \ 
\phi+\phi^3-2\phi^2 \\
&\ = \ 
\phi-1 \\
&\ = \ 
-\psi.
\end{aligned}
\end{equation}

Thus, among all legal moves, only $C_1$ and $S_2$ change the
value of $p_1^{(k)}(\phi)$. Each occurrence of $C_1$ contributes
$\psi$, while each occurrence of $S_2$ contributes
$-\psi$. Therefore,
\begin{equation}
p_1^{\mathrm{final}}(\phi)
-
p_1^{\mathrm{start}}(\phi)
\ = \ 
\psi MC_1-\psi MS_2.
\end{equation}
Dividing by $\psi$ gives
\begin{equation}
\frac{
p_1^{\mathrm{final}}(\phi)
-
p_1^{\mathrm{start}}(\phi)
}{\psi}
\ = \ 
MC_1-MS_2.\qedhere
\end{equation}
\end{proof}

To recover invariants at higher indices, we truncate the state polynomial at index $t \ge 2$. Ignoring boxes below $F_t$ turns index $t$ into a new artificial boundary, allowing us to isolate the quantities $MC_t + MS_t - MS_{t+1}$.

\begin{lemma}
For $2\leq t\leq T-1$, we define
\begin{equation}
p_t^{(k)}(x)
\ := \ \sum_{i=t}^{T}a_i^{(k)}x^{i-t+1}.
\end{equation} 
Let $p_t^{\mathrm{final}}(x)$ denote the corresponding polynomial
in the final Zeckendorf decomposition. Then
\begin{equation}
p_2^{\mathrm{final}}(\phi) \ = \ \phi(MC_1-MS_2)
+
(MC_2+MS_2-MS_3),
\end{equation}
and, for $3\leq t\leq T-1$,
\begin{equation}
p_t^{\mathrm{final}}(\phi) \ = \ \phi
\left(
MC_{t-1}+MS_{t-1}-MS_t
\right)
+
\left(
MC_t+MS_t-MS_{t+1}
\right) .
\end{equation}
\end{lemma}

\begin{proof}
We first consider
\begin{equation}
p_2^{(k)}(x)
\ = \ 
\sum_{i=2}^{T}a_i^{(k)}x^{i-1}.
\end{equation}
The change in $p_2^{(k)}(\phi)$ under a single legal move is
\begin{equation}
p_2^{(k+1)}(\phi)-p_2^{(k)}(\phi)
\ = \ 
\begin{cases}
\phi,
&\text{if the } (k+1)\text{\textsuperscript{st} move is }C_1,\\[1mm]
1,
&\text{if the } (k+1)\text{\textsuperscript{st} move is }C_2,\\[1mm]
1-\phi,
&\text{if the } (k+1)\text{\textsuperscript{st} move is }S_2,\\[1mm]
-1,
&\text{if the } (k+1)\text{\textsuperscript{st} move is }S_3,\\[1mm]
0,
&\text{otherwise}.
\end{cases}
\end{equation}

Since the initial state has no coins in boxes $i\geq 2$, $p_2^{\mathrm{start}}(x)\ = \ 0$.

Summing the contributions of all moves gives
\begin{equation}
p_2^{\mathrm{final}}(\phi) \ = \  \phi(MC_1-MS_2) + (MC_2+MS_2-MS_3).
\end{equation}

Now let $3\leq t\leq T-1$. For
\begin{equation}
p_t^{(k)}(x)
\ = \ 
\sum_{i=t}^{T}a_i^{(k)}x^{i-t+1},
\end{equation}
the change under a single move is
\begin{equation}
p_t^{(k+1)}(\phi)-p_t^{(k)}(\phi)
\ = \ 
\begin{cases}
\phi,
&\text{if the } (k+1)\text{\textsuperscript{st} move is }C_{t-1},\\[1mm]
1,
&\text{if the } (k+1)\text{\textsuperscript{st} move is }C_t,\\[1mm]
\phi,
&\text{if the } (k+1)\text{\textsuperscript{st} move is }S_{t-1},\\[1mm]
1-\phi,
&\text{if the } (k+1)\text{\textsuperscript{st} move is }S_t,\\[1mm]
-1,
&\text{if the } (k+1)\text{\textsuperscript{st} move is }S_{t+1},\\[1mm]
0,
&\text{otherwise}.
\end{cases}
\end{equation}

Again, $p_t^{\mathrm{start}}(x)\ = \ 0$. Therefore,
\begin{equation}
p_t^{\mathrm{final}}(\phi)
\ = \ 
\phi
\left(
MC_{t-1}+MS_{t-1}-MS_t
\right)+
\left(
MC_t+MS_t-MS_{t+1}
\right).\qedhere
\end{equation}
\end{proof}

\begin{restatedinvariant}
For every completed Zeckendorf game of $n$,
\begin{equation}
MC_i+MS_i-MS_{i+1}\ = \ MC_i^{\min},
\qquad
1\leq i\leq T-1,
\end{equation}
where $MS_1\ = \ 0$ and $MC_i^{\min}$ denotes the number of moves
$C_i$ in a shortest game of $n$.
\end{restatedinvariant}

\begin{proof}[Proof of Corollary~\ref{cor:intro-invariant}]
The shortest Zeckendorf game uses only combining moves, as proven in \cite{BairdSmith2020TheZeckGame}, so
$MS_j\ = \ 0$ for every $j$ in a shortest game.

The preceding lemmas show recursively that each quantity
\begin{equation}
MC_i+MS_i-MS_{i+1}
\end{equation}
is determined entirely by the initial state and the final
Zeckendorf decomposition. Hence it has the same value in every
complete game.

Evaluating this invariant on a shortest game gives
\begin{equation}
MC_i+MS_i-MS_{i+1}
\ = \ 
MC_i^{\min}.\qedhere
\end{equation}
\end{proof}

As an application of the polynomial invariants established
above, we recover a formula for the length of a Zeckendorf
game in terms of its combining vector. Let $L$ and $L^{\min}$
denote the lengths of an arbitrary completed game and a
shortest game of $n$, respectively. Then
\[
L-L^{\min}
=
\sum_{i=1}^{T-1}(T-i)
\left(MC_i-MC_i^{\min}\right).
\]
This identity is equivalent to \cite[Eq.~(3.16)]{CusenzaEtAl2022}.
Our derivation using polynomial invariants allows us to
extend this result naturally to the $m$-branch Zeckendorf
game.

\subsection{The $m$-branch Zeckendorf game}
\label{sec:m-branch}

We now study the $m$-branch Zeckendorf game introduced in
Definition~\ref{def:m-branch}.
The same legal combining and splitting moves are allowed on each
of the $m$ branches. The game terminates when no legal move is
available on any branch.

Unlike in the one-branch game, the terminal state is no longer unique: whenever a player performs $C_{1,b}$, they choose which branch receives the new coin, so different sequences of play can end with different distributions of value across the $m$ branches. Nevertheless, we show that the game always terminates (by collapsing all branches onto a single one-branch board) and that once the terminal branch values are fixed, the aggregate move-count invariants are uniquely determined.

\begin{figure}[h]
  \centering
  \includegraphics[draft=false, width=\linewidth]{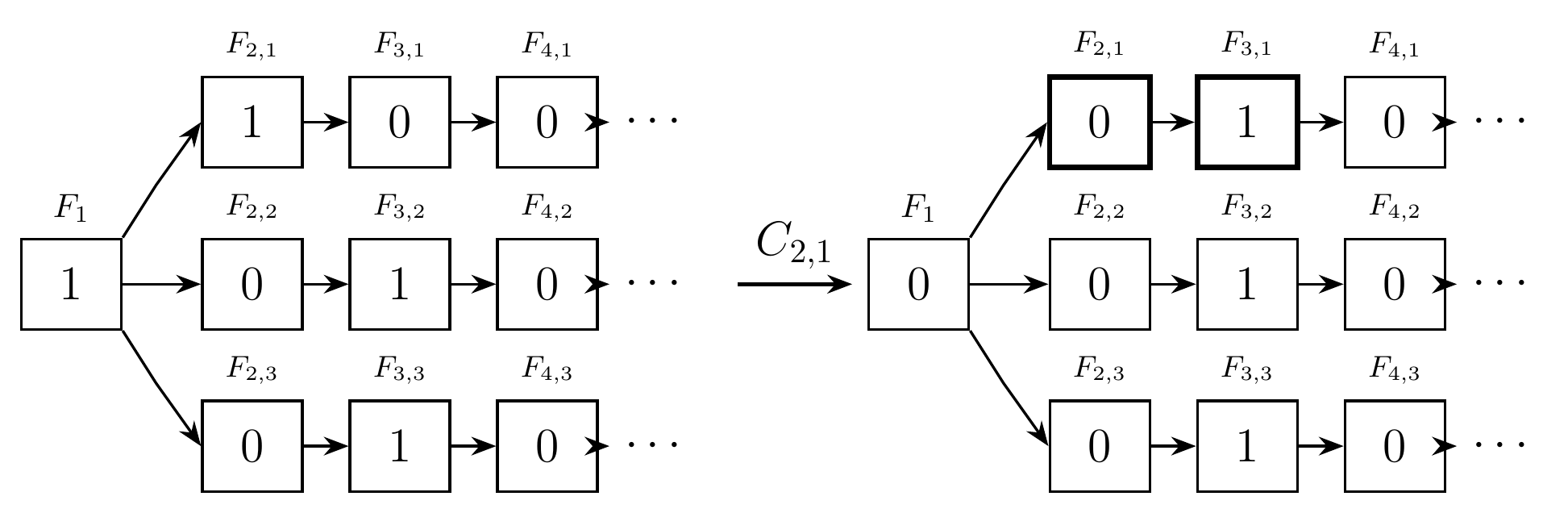}
  \caption{Effect of the $C_{2,1}$ move on a 3-branch board
  (repeated from Figure~\ref{fig:branch-move} for convenience).}
  \label{fig:branch-move-repeated}
\end{figure}

For each branch $b\in\{1,\ldots,m\}$, box $F_{i, b}$, and time $k$, let $a_{b,i}^{(k)}$, $i>1$, denote the number of coins in box $F_{i, b}$ of branch $b$ after $k$ moves. Let $a_{1,1}^{(k)}$ denote the number of coins in the box $F_{1}$ after $k$ moves.

\begin{lemma}[Termination of the $m$-branch Zeckendorf game]
For all positive integers $m$ and $n$, the $m$-branch
Zeckendorf game starting with $n$ coins in the shared box
$F_1$ terminates after finitely many moves, regardless of
the choices made during play.
\end{lemma}

\begin{proof}
Suppose, for contradiction, that there is an infinite
sequence of legal moves for some positive integers $m$
and $n$. Collapse the branches by identifying all boxes
$F_{i,b}$ with the single box $F_i$ for each $i\geq2$,
while retaining the shared box $F_1$.

Each move in the $m$-branch game then corresponds to a
legal move in the original Zeckendorf game. Thus the
infinite sequence would give an infinite sequence of
legal moves in the original game starting with $n$ coins
in $F_1$, contradicting
\cite[Theorem~1.2]{BairdSmith2020TheZeckGame}.
\end{proof}

Let $T$ be the largest Fibonacci index appearing in any of the
terminal branch decompositions, and let $a_{b,i}^{\mathrm{final}}$ denote the terminal number of coins in box $i>1$ of branch $b$.

For each branch $b$, define
\begin{equation}
n_b
\ := \ 
\sum_{i=2}^{T}
a_{b,i}^{\mathrm{final}}F_{i}.
\end{equation}
Thus, $n_b$ is the value represented on branch $b$ by all boxes
except the shared box $F_1$.

The terminal state determines a tuple
\begin{equation}
(n_1,\ldots,n_m).
\end{equation}
Since box $F_1$ is shared by all branches, if there are no coins in $F_1$ in the terminal state, then
\begin{equation}
n\ = \ n_1+\cdots+n_m.
\end{equation}
If exactly one coin is in box $F_1$ in the terminal state, then
\begin{equation}
n-1\ = \ n_1+\cdots+n_m.
\end{equation}
Note that there cannot be more than one coin in $F_1$ in the terminal state.

Let the total number of combining moves be
\begin{equation}
MC_i\ = \ \sum_{b=1}^m MC_{i, b}
\end{equation}
for $i\geq 1$ and the total number of splitting moves be
\begin{equation}
MS_i\ = \ \sum_{b=1}^m MS_{i, b}
\end{equation}
for $i\geq 2$.

\begin{theorem}
Consider an $m$-branch Zeckendorf game of $n$ that terminates
with a fixed tuple $(n_1,\ldots,n_m)$.
Then, for every $1\leq i\leq T-1$, the quantity
\begin{equation}
MC_i+MS_i-MS_{i+1}
\end{equation}
is the same for every game terminating with this tuple. Here we
use the convention $MS_1\ = \ 0$.
\end{theorem}

\begin{proof}
We first define a polynomial related to the game state at time $k$:
\begin{equation}
g_1^{(k)}(x_1, x_2, \ldots, x_m)\ := \ \sum_{i=1}^T a_{1, i}^{(k)}x_1^i+\sum_{i=2}^T a_{2, i}^{(k)}x_2^i+\cdots +\sum_{i=2}^T a_{m, i}^{(k)}x_m^i.
\end{equation}

We evaluate this polynomial at
\begin{equation}
(x_1,\ldots,x_m)
\ = \ 
(\phi,\ldots,\phi).
\end{equation}
A move on any branch changes $g_1^{(k)}(\phi,\ldots,\phi)$
in exactly the same way that a move changes $p_1^{(k)}(\phi)$
in the one-branch game. Here, whenever a move on branch $b$
involves $F_1$, we regard $F_1$ as belonging to branch $b$.

Consequently, all moves except $C_1$ and $S_2$ leave this value
unchanged. A move $C_1$ contributes $\psi$, while a move
$S_2$ contributes $-\psi$. Hence $MC_1-MS_2$ is determined by the initial state and the fixed terminal tuple.

For $2\leq t\leq T-1$, define
\begin{equation}
\begin{aligned}
g_t^{(k)}(x_1, x_2, \ldots, x_m)
&\ := \ \sum_{i=t}^T a_{1, i}^{(k)}x_1^{i-t+1}+\sum_{i=t}^T a_{2, i}^{(k)}x_2^{i-t+1}+\cdots +\sum_{i=t}^T a_{m, i}^{(k)}x_m^{i-t+1}\\
&\ = \ \sum_{b=1}^m \sum_{i=t}^T a_{b, i}^{(k)}x_b^{i-t+1}.
\end{aligned}
\end{equation}

As in the proof of the one-branch polynomial identity, evaluating
at $(\phi,\ldots,\phi)$ shows that
\begin{equation}
\phi
\left(
MC_{t-1}+MS_{t-1}-MS_t
\right)
+
\left(
MC_t+MS_t-MS_{t+1}
\right)
\end{equation}
is determined by the initial state and the fixed terminal tuple.

Since $MC_1-MS_2$ is already fixed, the identity for $t\ = \ 2$ implies that $MC_2+MS_2-MS_3$ is fixed.

Proceeding inductively in $t$, we conclude that
\begin{equation}
MC_t+MS_t-MS_{t+1}
\end{equation}
is fixed for every $2\leq t\leq T-1$.

Together with the case $t\ = \ 1$, this proves the result.
\end{proof}

\begin{corollary}
\label{cor:m-branch-invariant}
Suppose an $m$-branch Zeckendorf game of $n$ terminates with the
tuple
\begin{equation}
(n_1,\ldots,n_m).
\end{equation}
Then, for every $1\leq i\leq T-1$,
\begin{equation}\label{eq:display-048}
MC_i+MS_i-MS_{i+1}
\ = \ 
\sum_{b=1}^{m}
MC_i^{\min}(n_b),
\end{equation}
provided the comparison game on each branch is chosen to be a
shortest one-branch Zeckendorf game for $n_b$.
\end{corollary}

\begin{proof}
Since the preceding theorem guarantees that $MC_i + MS_i - MS_{i+1}$ depends only on $n$ and the terminal tuple $(n_1, \dots, n_m)$, we are free to compute its value on the simplest possible game reaching this tuple: one in which coins are assigned to their destination branches from the start and never interact across branches. For each branch $b$, consider a shortest one-branch Zeckendorf game of $n_b$. Such a game contains no splitting moves, so its
invariant is
\begin{equation}
MC_i^{\min}(n_b).
\end{equation}

If the final decomposition contains a coin in the root box $F_1$, remove that coin since it always stays in $F_1$. Now color the initial coins according to the branch on which they eventually terminate. Play the shortest game for the first
color, then the shortest game for the second color, and continue
in this way through all $m$ colors.

This produces an $m$-branch game terminating with the prescribed
tuple $(n_1,\ldots,n_m)$.

For this particular game, the total contribution to the invariant
is the sum of the contributions from the individual branches:
\begin{equation}
MC_i+MS_i-MS_{i+1}
\ = \ 
\sum_{b=1}^{m}
MC_i^{\min}(n_b).
\end{equation}

By the preceding theorem, the left-hand side depends only on the
terminal tuple and not on the particular sequence of moves.
Therefore the same identity holds for every $m$-branch game
terminating with $(n_1,\ldots,n_m)$.
\end{proof}

\begin{remark}
The significance of the preceding result is that it allows us
to analyze the move counts independently of how coins are
redistributed between branches throughout the game. Indeed,
the invariant depends only on the initial integer $n$ and
the terminal configuration, rather than on the particular
sequence of moves played.
\end{remark}

\begin{theorem}[Length of the $m$-branch Zeckendorf game]
Let $L$ denote the length of a completed $m$-branch
Zeckendorf game with terminal tuple $(n_1,\ldots,n_m)$.
Then
\begin{equation}
L\ = \
\sum_{b=1}^{m}\sum_{i=1}^{r}iMC_i^{\min}(n_b)
-\sum_{i=2}^{r}(i-1)MC_i.
\end{equation}
\end{theorem}

\begin{proof}
By Corollary~\ref{cor:m-branch-invariant}, we have
\begin{equation}
MC_i+MS_i-MS_{i+1}
\ = \ \sum_{b=1}^{m}MC_i^{\min}(n_b).
\end{equation}
Multiplying by $i$ and summing over all $i$, using
$MS_1\ = \ MS_{r+1}\ = \ 0$, yields
\begin{equation}
\sum_{i=1}^{r}iMC_i+\sum_{i=2}^{r}MS_i
\ = \
\sum_{b=1}^{m}\sum_{i=1}^{r}iMC_i^{\min}(n_b).
\end{equation}
Since
\begin{equation}
L\ = \ \sum_{i=1}^{r}MC_i+\sum_{i=2}^{r}MS_i,
\end{equation}
rearranging gives
\begin{equation}
L\ = \
\sum_{b=1}^{m}\sum_{i=1}^{r}iMC_i^{\min}(n_b)
-\sum_{i=2}^{r}(i-1)MC_i,
\end{equation}
as required.
\end{proof}

\begin{corollary}
The length $L$ of any $m$-branch Zeckendorf game of $n$
satisfies
\begin{equation}
L\ \leq\ \frac{3+\sqrt{5}}{2}n.
\end{equation}
\end{corollary}

\begin{proof}
Since the shared root is counted in each branch, we have
\begin{equation}
\sum_{b=1}^{m}n_b\ \leq\ n.
\end{equation}
By the preceding corollary and the one-branch upper
bound obtained in \cite{CusenzaEtAl2022}, we obtain
\begin{equation}
\begin{aligned}
L
&\ \leq\ \sum_{b=1}^{m}\sum_{i=1}^{T-1}
iMC_i^{\min}(n_b)\\
&\ \leq\ \frac{3+\sqrt{5}}{2}\sum_{b=1}^{m}n_b\\
&\ \leq\ \frac{3+\sqrt{5}}{2}n,
\end{aligned}
\end{equation}
as required.
\end{proof}

\begin{corollary}[Shortest $m$-branch Zeckendorf game]
Let $L_m^{\min}(n)$ denote the length of the shortest
$m$-branch Zeckendorf game of $n$. Then
\begin{equation}
L_m^{\min}(n)
\ = \ n-\max_{(n_1,\ldots,n_m)\in\mathcal{T}_m(n)}
\left(\varepsilon+\sum_{b=1}^{m}Z(n_b)\right),
\end{equation}
where $\mathcal{T}_m(n)$ denotes the set of admissible
terminal tuples and $\varepsilon\in\{0,1\}$ denotes the
number of coins in the shared root in the corresponding
terminal configuration.
\end{corollary}

\begin{proof}
Summing the identity in
Corollary~\ref{cor:m-branch-invariant} over $i$,
the splitting terms telescope, giving
\begin{equation}
\sum_{i=1}^{T-1}MC_i
\ = \ \sum_{b=1}^{m}(n_b-Z(n_b)).
\end{equation}
Since
\begin{equation}
\sum_{b=1}^{m}n_b\ = \ n-\varepsilon,
\end{equation}
we obtain
\begin{equation}
L\ = \ n-\varepsilon-\sum_{b=1}^{m}Z(n_b)
+\sum_{i=2}^{T-1}MS_i.
\end{equation}
Since every admissible terminal tuple can be attained
using only combining moves, the minimum is attained
by maximizing $\varepsilon+\sum_{b=1}^{m}Z(n_b)$
and playing no splitting moves, as required.
\end{proof}

\begin{remark}
Intuitively, a shortest $m$-branch Zeckendorf game is obtained
by maximizing the number of coins remaining on the board
without playing any splitting moves.
\end{remark}

\begin{corollary}[Lower bound on the shortest $m$-branch Zeckendorf game]
Let $L_m^{\min}(n)$ denote the length of the shortest
$m$-branch Zeckendorf game played with $n$ coins.
Let $k \geq 0$ be the unique integer satisfying
\begin{equation}
m(F_{2k}-1) \ \leq \ n+m-1
\ < \ m(F_{2k+2}-1),
\end{equation}
where we take $F_0 = 1$, and define
\begin{equation}
q \ := \ \left\lfloor
\frac{n+m-1-m(F_{2k}-1)}
{F_{2k+2}-F_{2k}}
\right\rfloor.
\end{equation}
Then
\begin{equation}
L_m^{\min}(n) \ \geq \ n-mk-q.
\end{equation}
\end{corollary}

\begin{proof}
Let $(n_1,\ldots,n_m)$ be the terminal tuple of an
$m$-branch Zeckendorf game, and let $\varepsilon\in\{0,1\}$
denote the number of coins in the shared root.
For each branch $b$, define
\begin{equation}
s_b\ :=\ Z(n_b)+\varepsilon.
\end{equation}
Thus, $s_b$ counts the terminal summands on branch $b$,
including the shared root if it is occupied.

Since the smallest integer whose Zeckendorf
decomposition contains $s_b$ summands is
$F_{2s_b}-1$, we have
\begin{equation}
n_b+\varepsilon\ \geq\ F_{2s_b}-1.
\end{equation}
Consequently,
\begin{equation}
\sum_{b=1}^{m}(F_{2s_b}-1)
\ \leq\ \sum_{b=1}^{m}(n_b+\varepsilon)
\ =\ n+(m-1)\varepsilon
\ \leq\ n+m-1.
\end{equation}

Define $f(s)\ :=\ F_{2s}-1$. If two branches satisfy
$s_a\ \geq\ s_b+2$, then
\begin{equation}
f(s_a)-f(s_a-1)
\ =\ F_{2s_a-1}
\ >\ F_{2s_b+1}
\ =\ f(s_b+1)-f(s_b).
\end{equation}
Rearranging gives
\begin{equation}
f(s_a)+f(s_b)
\ >\ f(s_a-1)+f(s_b+1).
\end{equation}
Thus, for a fixed total number of summands,
$\sum_{b=1}^{m}f(s_b)$ is minimized when the numbers
of summands on any two branches differ by at most one.

Suppose, for contradiction, that
\begin{equation}
\sum_{b=1}^{m}s_b\ \geq\ mk+q+1.
\end{equation}
By the preceding balancing argument and the definition
of $q$, we obtain
\begin{equation}
\begin{aligned}
\sum_{b=1}^{m}f(s_b)
&\ \geq\ mf(k)+(q+1)(f(k+1)-f(k))\\
&\ >\ n+m-1,
\end{aligned}
\end{equation}
a contradiction. Therefore,
\begin{equation}
\sum_{b=1}^{m}s_b\ \leq\ mk+q.
\end{equation}

Since the shared root is counted only once in the
actual terminal configuration, the number of remaining
coins is
\begin{equation}
\sum_{b=1}^{m}s_b-(m-1)\varepsilon
\ \leq\ mk+q.
\end{equation}

Finally, every combining move reduces the number of
coins by one, whereas every splitting move preserves
the number of coins. Hence
\begin{equation}
L_m^{\min}(n)\ \geq\ n-mk-q,
\end{equation}
as desired.
\end{proof}

\begin{remark}
The lower bound is obtained by treating the branches as separate
entities and observing that the minimum required value occurs when
the terminal summands are distributed as evenly as possible.
\end{remark}

%%%%%%%%%%%%%%%%%%%%%%%%%%%%%%%%%%%%%%%%%
\section*{Acknowledgements}
We thank the following institutions and funding bodies for
their support: the National Science Foundation
(NSF Grant DMS2241623), Williams College, the Finnerty Fund,
Emmanuel College, University of Cambridge, and the
University of Michigan.
\\
\\
During the preparation of this manuscript, the authors used
ChatGPT (OpenAI, GPT-6.2) to assist with computational aspects
of the proofs, numerical verification, and improvements to
the exposition and \LaTeX{} formatting. The authors have
reviewed the terms of use of the AI tool and confirmed its
suitability for publication. The authors have verified the
originality and accuracy of the manuscript and take full
responsibility for its mathematical results, references,
and overall content.

\section*{Disclosure statement}
No conflict of interest has been reported by the authors.

%%%%%%%%%%%%%%%%%%%%%%%%%%%%%%%%%%%%%%%%%

\medskip
%AMS classifications available at https://mathscinet.ams.org/mathscinet/freetools/msc-search
\noindent MSC2020: 11B39, 91A46


\nocite{*}
\begin{thebibliography}{9999}

\bibitem{BairdSmith2019TheGen}
Baird-Smith, P., Epstein, A., Flint, K., Miller, S. J. (2019).
The generalized Zeckendorf game.
\emph{Fibonacci Quart.} 57(5): 1--14.
\href{https://doi.org/10.1080/00150517.2019.12427612}
{doi.org/10.1080/00150517.2019.12427612}

\bibitem{BairdSmith2020TheZeckGame}
Baird-Smith, P., Epstein, A., Flint, K., Miller, S. J. (2020).
The Zeckendorf game.
In: Nathanson, M. B., ed.
\emph{Combinatorial and Additive Number Theory III}.
Springer Proceedings in Mathematics \& Statistics, vol. 297.
Springer, pp. 25--38.
\href{https://doi.org/10.1007/978-3-030-31106-3_3}
{doi.org/10.1007/978-3-030-31106-3\_3}

\bibitem{BattermanEtAl2023}
Batterman, Z. X., Jambhale, A., Miller, S. J.,
Narayanan, A. L., Sharma, K., Yang, A. K., Yao, C. (2023).
The reversed Zeckendorf game.
\href{https://arxiv.org/abs/2309.12748}
{arXiv.org/abs/2309.12748}.

\bibitem{bortnovskyi2026}
Bortnovskyi, I., Lucas, M., Miller, S. J.,
Vranesko, I., Watson, R., White, C. (2026).
The ordered Zeckendorf game.
\href{https://arxiv.org/abs/2508.20222}
{arXiv.org/abs/2508.20222}.

\bibitem{Brown1965}
Brown, J. L., Jr. (1965).
A new characterization of the Fibonacci numbers.
\emph{Fibonacci Quart.} 3(1): 1--8.
\href{https://www.fq.math.ca/Scanned/3-1/brown.pdf}
{fq.math.ca/Scanned/3-1/brown.pdf}

\bibitem{Car68}
Carlitz, L. (1968).
Fibonacci representations.
\emph{Fibonacci Quart.} 6(4): 193--220.

\bibitem{CheighEtAl2025}
Cheigh, J., Dantas e Moura, G. Z., Jeong, R.,
Lehmann Duke, J., Milgrim, W., Miller, S. J.,
Ngamlamai, P. (2025).
Towards the Gaussianity of random Zeckendorf games.
In: Nathanson, M. B., ed.
\emph{Combinatorial and Additive Number Theory VI}.
Springer Proceedings in Mathematics \& Statistics, vol. 464.
Springer, pp. 65--99.
\href{https://doi.org/10.1007/978-3-031-65064-2_4}
{doi.org/10.1007/978-3-031-65064-2\_4}

\bibitem{CusenzaEtAl2022}
Cusenza, A., Dunkelberg, A., Huffman, K., Ke, D.,
McClatchey, M., Miller, S. J., Mizgerd, C.,
Tiwari, V., Ye, J., Zheng, X. (2022).
Bounds on Zeckendorf games.
\emph{Fibonacci Quart.} 60(1): 57--71.
\href{https://doi.org/10.1080/00150517.2022.12427498}
{doi.org/10.1080/00150517.2022.12427498}

\bibitem{Day60}
Daykin, D. E. (1960).
Representation of natural numbers as sums of
generalised Fibonacci numbers.
\emph{J. London Math. Soc.} s1-35(2): 143--160.
\href{https://doi.org/10.1112/jlms/s1-35.2.143}
{doi.org/10.1112/jlms/s1-35.2.143}

\bibitem{GarciaFernandezsesmaEtAl2024}
Garcia-Fernandezsesma, D., Miller, S. J.,
Rascon, T., Vandegrift, R., Yamin, A. (2024).
The accelerated Zeckendorf game.
\emph{Fibonacci Quart.} 62(1): 3--14.
\href{https://doi.org/10.1080/00150517.2024.12427372}
{doi.org/10.1080/00150517.2024.12427372}

\bibitem{KKMW11}
Kolo{\u{g}}lu, M., Kopp, G. S., Miller, S. J.,
Wang, Y. (2011).
On the number of summands in Zeckendorf decompositions.
\emph{Fibonacci Quart.} 49(2): 116--130.

\bibitem{Lek52}
Lekkerkerker, C. G. (1952).
Voorstelling van natuurlijke getallen door een som
van getallen van Fibonacci.
\emph{Simon Stevin} 29: 190--195.

\bibitem{LiEtAl2020}
Li, R., Li, X., Miller, S. J., Mizgerd, C.,
Sun, C., Xia, D., Zhou, Z. (2020).
Deterministic Zeckendorf games.
\emph{Fibonacci Quart.} 58(5): 152--160.

\bibitem{MillerNewlon2020}
Miller, S. J., Newlon, A. (2020).
The Fibonacci quilt game.
\emph{Fibonacci Quart.} 58(2): 157--168.

\bibitem{MillerSosisYe2022}
Miller, S. J., Sosis, E., Ye, J. (2022).
Winning strategies for generalized Zeckendorf games.
\emph{Fibonacci Quart.} 60(3): 270--292.
\href{https://doi.org/10.1080/00150517.2022.12427445}
{doi.org/10.1080/00150517.2022.12427445}

\bibitem{MillerWang2014}
Miller, S. J., Wang, Y. (2014).
Gaussian behavior in generalized Zeckendorf decompositions.
\emph{Springer Proceedings in Mathematics \& Statistics}.
Springer New York, pp. 159--173.
\href{https://doi.org/10.1007/978-1-4939-1601-6_12}
{doi.org/10.1007/978-1-4939-1601-6\_12}

\bibitem{Zec72}
Zeckendorf, {\'E}. (1972).
Repr{\'e}sentation des nombres naturels par une somme
de nombres de Fibonacci ou de nombres de Lucas.
\emph{Bull. Soc. Roy. Sci. Li\`ege} 41: 179--182.

\bibitem{AlbertiEtAlLongest}
Alberti, N., Cao, L., Daniewski, K., Gavranovi{\'c}, N.,
Gebre, A., Miller, S. J., Palomares, M., Pradhan, D.,
and Upton, E. (2026).
The Longest Zeckendorf Game.
Preprint.

\end{thebibliography}
\end{document}